\documentclass[11pt,reqno,twoside]{amsart}
\usepackage[T1]{fontenc}
\usepackage{lmodern}

\usepackage{amsmath,amssymb,mathtools}
\usepackage{microtype}
\usepackage[a4paper,margin=27mm]{geometry}
\usepackage{xcolor}
\definecolor{cite}{rgb}{.55,0,.32}
\usepackage[colorlinks,linkcolor=black,citecolor=cite,urlcolor=cite,
  bookmarksdepth=2,pdfauthor={Karim Alexander Adiprasito and Mingzhi Zhang},
  pdftitle={Unimodality of the hypersimplex}]{hyperref}

\numberwithin{equation}{section}
\newtheorem{mthm}{Theorem}

\newtheorem{mcor}[mthm]{Corollary}
\newtheorem{thm}{Theorem}[section]
\newtheorem{lem}[thm]{Lemma}
\newtheorem*{question}{Question}
\newcommand{\R}{\mathbb R}
\newcommand{\Z}{\mathbb Z}
\newcommand{\E}{\mathbb E}
\newcommand{\Prob}{\mathbb P}
\newcommand{\one}{\mathbf 1}
\newcommand{\abs}[1]{\lvert#1\rvert}
\DeclareMathOperator{\supp}{supp}

\newcommand{\arxiv}[1]{\href{https://arxiv.org/abs/#1}{arXiv:#1}}

\title{Unimodality of the hypersimplex}
\author[Karim Adiprasito]{Karim Alexander Adiprasito}
\address{Karim Adiprasito and Mingzhi Zhang, Sorbonne Universit\'e and
  Universit\'e Paris Cit\'e, CNRS, IMJ-PRG, F-75005 Paris, France}
\email{adiprasito@imj-prg.fr \emph{and} mingzhi.zhang@imj-prg.fr}
\author[Mingzhi Zhang]{Mingzhi Zhang}
\date{23.12.2026}

\begin{document}

\begin{abstract}
Consider the triangulation of the hypersimplex into alcoves. Is its
$h$-vector unimodal? We show that it is. To this end we group the decorated
partitions of Early and Kim according to their block sizes. Each
summand so obtained is a real-rooted cyclic descent polynomial.
The difficulty is that the largest coefficients of these polynomials
need not occur in the same degree.

In rank three we show that all roots of the $h^*$-polynomial are
simple and negative. We also include, for completeness, our earlier
proof of eventual real-rootedness in every fixed rank.
\end{abstract}

\maketitle

\section{Introduction}

\subsection{The hypersimplex}
Consider the unit cube in $\R^n$, and slice it by the hyperplane
$\sum x_i=k$, for $k$ an integer strictly between $0$ and $n$. We
obtain the \textbf{hypersimplex}
\[
  \Delta_{k,n}=\Bigl\{x\in[0,1]^n:\ \sum_{i=1}^n x_i=k\Bigr\}.
\]
We refer to $k$ as its rank. How many simplices are there in a
unimodular triangulation of
$\Delta_{k,n}$?

If we ask for the number of facets, the answer is the Eulerian
number counting permutations of $n-1$ letters with $k-1$ descents.
Indeed, this is the normalized volume of the hypersimplex, as one
sees from Stanley's beautiful triangulation~\cite{Sta77}. We could
as well have considered the triangulation of Sturmfels~\cite{Stu96}.
As Lam and Postnikov~\cite{LP07} observed, the two coincide with
each other and with their alcoved and circuit triangulations.

What if we ask for the faces of \emph{all} dimensions? Recall that
the $h$-polynomial of any unimodular triangulation of a lattice
polytope $P$ of dimension $d$ is given by the numerator in
\[
  \sum_{s\ge0}\abs{sP\cap\Z^N}\,t^s
  =\frac{h^*(P;t)}{(1-t)^{d+1}},
  \qquad P\subseteq\R^N.
\]
Indeed, a relatively open $i$-simplex of the triangulation contributes
$(t/(1-t))^{i+1}$ to the series, the empty face accounting for the
constant term. The numerator makes sense, by Ehrhart's
theorem~\cite{Ehr62}, quite independently of the existence of such a
triangulation, and has nonnegative integral coefficients by a theorem
of Stanley~\cite{Sta80}.

Do these coefficients first increase and then decrease, allowing
equalities, in the case of the hypersimplex? See for instance
Braun~\cite{Bra16}.

\begin{mthm}\label{mthm:unimodal}
The $h^*$-vector of every hypersimplex is unimodal.
\end{mthm}

One might have hoped to deduce this simply from the existence of a
regular unimodular triangulation. Indeed, it was conjectured much more
generally that the $h^*$-vector of any lattice polytope with the
integer decomposition property is unimodal. Here we ask that every
lattice point of $sP$ be a sum of $s$ lattice points of $P$.
Ferroni~\cite{Fer26} recently disproved the conjecture. His examples
even admit regular unimodular flag triangulations, and can be chosen
smooth.

\subsection{Where is the maximum?}
Let us abbreviate $h^*(\Delta_{k,n};t)$ to $H_{k,n}(t)$.
There are two rather different ways of getting at its coefficients,
both of which we shall use. One is by inclusion and exclusion, as in
the work of Katzman~\cite{Kat05}. The other, conjectured by
Early~\cite{Ear17} and proved by Kim~\cite{Kim20}, interprets the
coefficients in terms of decorated ordered set partitions. For the
related question concerning half-open hypersimplices see Li~\cite{Li12}.

Let us give some indication of why the latter interpretation is
useful. Fix the sizes of the blocks. What we are left with is the
enumeration of words of prescribed content by their cyclic descents.
The corresponding polynomial is real-rooted. Summing over the
possible sizes expresses $H_{k,n}$ as a positive linear combination
of these polynomials.

What have we gained? Even unimodality is easily lost upon taking
sums. And indeed, take $n=2k$. The partition into one block
contributes the constant polynomial. For $k$ blocks of size two,
on the other hand, the mean number of descents is
$\frac n2-\frac{n}{2(n-1)}$.

The point is that we can ask which of the summands contribute to
\emph{a given coefficient}. Say we wish to compare the coefficients
in degrees $d-1$ and $d$. We choose a decorated partition of winding
number $d-1$ uniformly at random. How unequal can we expect its block
sizes to be? This, by a simple formula for the expected number of
descents, tells us how far to the left the mean of the corresponding
summand has moved. The essential estimate is Lemma~\ref{lem:conditioning},
where we split off a block while keeping the winding number fixed.

This leaves us with at most three consecutive indices at which to
check concavity. Here we can afford to average over \emph{all}
partitions. We carry this out in Section~\ref{sec:unimodality} for
$n>400$ and $4\le k\le n/2$. The small ranks will have been disposed
of by then, and the remaining finite verification is given in
Section~\ref{sec:finite}. Throughout we may interchange $k$ and $n-k$
by the reflection $x\mapsto\one-x$.

\subsection{What about the roots?}
It is quite conceivable that $H_{k,n}$ itself is real-rooted.
Ferroni~\cite[p.~256]{Fer22} verified this for $n\le200$. In rank
two this is a theorem of Ferroni, Jochemko and Schr\"oter
\cite[Theorem~1.3]{FJS22}. We proved real-rootedness in rank
three in~\cite{AZ26}. Here we also obtain simplicity.

\begin{mthm}\label{mthm:rankthree}
For $n\ge6$, the polynomial $H_{3,n}$ has degree $\lfloor 2n/3\rfloor$.
All its roots are negative, real and simple.
\end{mthm}

\begin{mcor}\label{mcor:rankthree}
The $h^*$-vector of the hypersimplex of rank three is log-concave
and, in particular, unimodal.
\end{mcor}

Indeed, apply Newton's inequalities~\cite[Lemma~1.1]{Bra15}
and use reflection for $n=4,5$.

Curiously, it is the alternating sum for $H_{k,n}$ that helps
here. Its first summand already has as many real roots as we could
ask for. How much can the remaining summands do to them?

For fixed rank we proved the following in our earlier preprint on
HAL~\cite{AZ26}. For completeness we have incorporated the
argument in Section~\ref{sec:eventual}.

\begin{mthm}\label{mthm:eventual}
For every $k\ge3$ there is an $N(k)$ such that, for $n\ge N(k)$,
all roots of $H_{k,n}$ are negative, real and simple. Its degree is
$\lfloor n(k-1)/k\rfloor$.
\end{mthm}

\medskip
\textbf{Acknowledgements.}
This work was supported by the European Research Council under
Horizon Europe, grant 101045750 (HodgeGeoComb).

Once we had reduced Theorem~\ref{mthm:unimodal}
to a finite computation, we used a program generated by a personal open-weight model to check the remaining cases. We also used it help writing the text. The math is due to the authors (except for the finite check), and we are still aiming to find a more conceptual proof. 

\section{Counting lattice points}\label{sec:counting}

Let us first recall the inclusion-exclusion formula. Write
$S_a(z)=1+z+\cdots+z^{a-1}$, and let $[z^j]$ denote the extraction
of the coefficient of $z^j$, understood to be zero for $j<0$.
Counting weak compositions of $ks$ into $n$ parts at most $s$, we get
\begin{equation}\label{eq:count}
  L(s)=\abs{s\Delta_{k,n}\cap\Z^n}
  =[z^{ks}]S_{s+1}(z)^n
  =\sum_{j=0}^{k-1}(-1)^j\binom nj
     \binom{(k-j)s+n-1-j}{n-1}.
\end{equation}
Indeed, for each of $j$ prescribed parts we subtract $s+1$, and
for $j\ge k$ there is nothing left to count. As usual in these
counts, a binomial coefficient vanishes if its upper argument is
smaller than its lower one.

To pass to the numerator, consider, for $a\ge1$ and $b\ge0$, the
weak compositions of $as-b$. Write their parts as $au_i+v_i$,
$0\le v_i<a$. If the remainders add up to $ad-b$, then
$s=d+\sum_i u_i$. Summing first over the $u_i$ we obtain
\[
 (1-t)^n\sum_{s\ge0}\binom{as+n-1-b}{n-1}t^s
 =\sum_{d\ge0}\bigl([z^{ad-b}]S_a(z)^n\bigr)t^d.
\]
Apply this with $a=k-j$ and $b=j$ in~\eqref{eq:count} to obtain
Katzman's formula~\cite{Kat05} in the form given by Kim~\cite{Kim20},
\begin{equation}\label{eq:hstar}
 H_{k,n}(t)=\sum_{j=0}^{k-1}(-1)^j\binom nj
   \sum_{d\ge0}\bigl([z^{(k-j)d-j}]S_{k-j}(z)^n\bigr)t^d.
\end{equation}

\subsection{The degree}
We may as well record the degree at this point. Let $I(s)$ count
the lattice points in the relative interior of $s\Delta_{k,n}$
for $s\ge1$, and put $I(0)=0$. This time the parts lie between
$1$ and $s-1$. Subtracting one from each, we get
\begin{equation}\label{eq:interior}
 I(s)=\sum_{j=0}^{k-1}(-1)^j\binom nj
        \binom{ks-1-(s-1)j}{n-1}\qquad(s\ge1).
\end{equation}
This is just $(-1)^{n-1}L(-s)$ by~\eqref{eq:count}, evaluating
the binomials there as polynomials. Hence, writing
$H_{k,n}(t)=\sum_d h_dt^d$, we have
\[
 L(s)=\sum_{d=0}^{n-1}h_d\binom{s+n-1-d}{n-1},
 \qquad
 I(s)=\sum_{d=0}^{n-1}h_d\binom{s+d-1}{n-1}\quad(s\ge1),
\]
and consequently
\begin{equation}\label{eq:reciprocity}
 (1-t)^n\sum_{s\ge1}I(s)t^s=t^nH_{k,n}(1/t).
\end{equation}
Now $I(s)>0$ precisely when $n\le ks\le n(s-1)$, as one sees
by distributing $ks-n$ units among the $n$ parts, at most $s-2$
to a part. For $k\le n/2$ the first such $s$ is $\lceil n/k\rceil$.
Thus
\begin{equation}\label{eq:degree}
 \deg H_{k,n}=n-\lceil n/k\rceil
 =\left\lfloor\frac{n(k-1)}k\right\rfloor\qquad(k\le n/2).
\end{equation}

\section{Ranks two and three}\label{sec:lowrank}

\subsection{Rank two as an amuse-bouche}\label{ssc:ranktwo}
In rank one we have a unimodular simplex. In rank two
\eqref{eq:hstar} reads
\[
 H_{2,n}(t)=\sum_{d\ge0}\binom n{2d}t^d-nt.
\]
Let us see directly why this is unimodal. The even binomial
coefficients are unimodal, and we have tampered only with the
coefficient of $t$. But for $n\ge5$,
\[
  1\le\binom n2-n=\frac{n(n-3)}2\le\binom n4,
\]
the last inequality amounting to $(n-5)(n+2)\ge0$. This leaves
$H_{2,3}=1$ and $H_{2,4}=(1+t)^2$.

\subsection{Every third coefficient of a trinomial power}
Let us now turn to rank three. Put $H_n=H_{3,n}$, $n\ge6$, and
$D=\lfloor2n/3\rfloor$. We have
\begin{equation}\label{eq:H3}
 H_n(t)=A_n(t)-nB_n(t)+\binom n2t^2,
\end{equation}
where
\[
 A_n(t)=\sum_{d\ge0}\bigl([z^{3d}](1+z+z^2)^n\bigr)t^d,
 \qquad B_n(t)=\sum_{d\ge1}\binom n{2d-1}t^d.
\]
Where should we look for the sign changes of $H_n$? Consider the
three cube roots of $-r^3$, $r>0$. Two of them are closer to $1$
than the third. In the expression
\[
 A_n(-r^3)=\frac13\sum_{z^3=-r^3}(1+z+z^2)^n
          =\frac{(1+r^3)^n}{3}\sum_{z^3=-r^3}\frac1{(1-z)^n}
\]
we shall use precisely these two to prescribe the signs.

Write $q=1-r+r^2$, $\theta=-\arg(1-re^{\mathrm i\pi/3})$ and
$\phi=\arctan(r^{3/2})$. Then
\[
 A_n(-r^3)=\frac{(1+r^3)^n}3
  \left(\frac{2\cos(n\theta)}{q^{n/2}}+\frac1{(1+r)^n}\right).
\]
Taking the odd part of $(1+\mathrm i r^{3/2})^n$ gives likewise
\[
 B_n(-r^3)=-r^{3/2}(1+r^3)^{n/2}\sin(n\phi).
\]
Hence, setting $g(r)=r^{3/2}/(1+r)^{n/2}$ and using
$1+r^3=(1+r)q$, we obtain
\begin{equation}\label{eq:norm3}
 \frac{3q^{n/2}}{2(1+r^3)^n}H_n(-r^3)=\cos(n\theta)+E_n(r),
\end{equation}
where
\begin{equation}\label{eq:E3}
 E_n(r)=\frac12\left(\frac{\sqrt q}{1+r}\right)^n
       +\frac{3n}2g(r)\sin(n\phi)+\frac{3n(n-1)}4g(r)g(r^3).
\end{equation}

\begin{proof}[Proof of Theorem~\ref{mthm:rankthree}]
Assume first that $n\ge9$. The angle $\theta$ increases from $0$
to $2\pi/3$, as $\theta'(r)=\sqrt3/(2q)$. For $1\le j<D$, let $r_j$ be given by
$n\theta(r_j)=j\pi$. We only have to estimate the error at these
$D-1$ points.

Notice first that
\[
 \frac{1+r}{\sqrt q}=2\cos(\theta-\pi/3).
\]
At the points in question, $\pi/n\le\theta\le2\pi/3-\pi/n$.
By concavity of $\log(2\cos(u-\pi/3))$ between $0$ and $\pi/6$,
\[
 2\cos(\theta-\pi/3)\ge2\cos(\pi/n-\pi/3)
 \ge (\sqrt3)^{6/n}.
\]
This bounds the first term of~\eqref{eq:E3} by $1/54$.

For the remaining two terms we need but one maximum. It is attained at
$r=3/(n-3)$ and gives
\[
 M_n=\frac{3n}2\max_{r>0}g(r)
 =\frac{3n}2\left(\frac3{n-3}\right)^{3/2}
                \left(1-\frac3n\right)^{n/2}.
\]
This decreases with $n$, as its logarithmic derivative is
$1/n+\frac12\log(1-3/n)<0$. Thus for $n\ge9$ we have
\[
 \abs{E_n(r_j)}\le\frac1{54}+M_n+\frac{M_n^2}3
 \le\frac1{54}+\frac{4\sqrt3}9+\frac{16}{81}<1.
\]
It follows from~\eqref{eq:norm3} that $H_n(-r_j^3)$ has sign
$(-1)^j$. Adjoin the values at zero and at a sufficiently large
$r$, of signs $+$ and $(-1)^D$ respectively, by~\eqref{eq:degree}.
This gives $D$ sign changes, and exhausts the degree.

For the three remaining cases we can simply give the points at
which to evaluate $H_n(-x)$. In each row the signs alternate,
starting with $+$, as one checks from~\eqref{eq:H3}.
\[
 \begin{array}{c|l|l}
 n & (h_0,\ldots,h_D) & x\\ \hline
 6 &(1,14,36,14,1)&0,\ 1/8,\ 1/2,\ 3,\ +\infty\\
 7 &(1,28,133,119,21)&0,\ 1/8,\ 1/2,\ 3,\ +\infty\\
 8 &(1,48,364,568,202,8)&0,\ 1/8,\ 1/2,\ 1,\ 3,\ +\infty
 \end{array}
\]
Here $+\infty$ indicates the sign of the leading term.
\end{proof}

\section{Unimodality in arbitrary rank}\label{sec:unimodality}

Let us return to Theorem~\ref{mthm:unimodal}. We write
$H(t)=H_{k,n}(t)=\sum_d h_dt^d$, and prove a little more than we need.

\begin{thm}\label{thm:ranges}
Assume $n>400$ and $4\le k\le n/2$. Set
\[
 M=\frac{n^2(1-1/k)}{2(n-1)}.
\]
Then
\begin{align*}
 h_d&\ge h_{d-1} &&\text{for }1\le d\le M-2.7,\\
 2h_d&>h_{d-1}+h_{d+1} &&\text{for }M-2.7<d<M,\\
 h_d&\ge h_{d+1} &&\text{for }d\ge M.
\end{align*}
\end{thm}

Indeed, put $\delta_d=h_d-h_{d-1}$. In the interval left open by
the first and last inequalities we have $\delta_{d+1}<\delta_d$.
Hence a strict decrease can never be followed by an increase.

For the remainder of this section take $n,k$ as in
Theorem~\ref{thm:ranges} and put $r=n/k$.

\subsection{Forgetting the decorations}\label{ssc:mixture}
Recall the interpretation of $h_d$ due to Early and Kim
\cite{Ear17,Kim20}. Partition $\{1,\ldots,n\}$ into cyclically
ordered blocks, each decorated with a positive integer strictly
smaller than its cardinality. The decorations add up to $k$. Place
the blocks on a circle of circumference $k$, the decoration of a
block indicating the distance to the next one. Travel from the
block of $1$ to that of $2$, from there to that of $3$, and so on,
finally returning from $n$ to $1$, always in the prescribed direction
and staying put if the two blocks coincide. Then $h_d$ counts the
partitions for which we have gone around the circle $d$ times.

Now cut the circle just before one of the blocks and number the
blocks accordingly. Write $w_j$ for the number of the block
containing $j$. When do we pass the cut? Precisely when
$w_j>w_{j+1}$, with $w_{n+1}=w_1$. In particular, once we have
fixed the blocks and their cyclic order, we can forget the
decorations altogether in computing the winding number.

For a vector $m=(m_1,\ldots,m_\ell)$ of nonnegative integers of
sum $n$, put
\[
 C_m(t)=\sum_w t^{\#\{j:\,w_j>w_{j+1}\}},\qquad
 a_d(m)=[t^d]C_m(t),
\]
where we sum over words containing $m_i$ copies of $i$, with the
positions distinguished. Write $p_i$ for the decoration and
$q_i=m_i-p_i$. As there are $\ell$ choices of where to cut, we get
\begin{equation}\label{eq:mixture}
 H(t)=\sum_{\ell=1}^k\frac1\ell
 \sum_{\substack{p_1+\cdots+p_\ell=k,\ q_1+\cdots+q_\ell=n-k\\
                  p_i,q_i\ge1}} C_{p+q}(t).
\end{equation}

\subsection{Inserting a letter}
We need two properties of this enumeration. Both follow from
considering what happens as we add a letter to a word.

\begin{lem}\label{lem:realrooted}
The roots of $C_m$ are real and nonpositive. Moreover, put
$F_d(v)=\binom{d+v-1}{v}$ for $d\ge1$. Then
\[
 \frac{a_d(m)}{\prod_i F_d(m_i)}
\]
is symmetric in the multiplicities and does not decrease if we
replace two of them, say $A,b$, by $A-1,b+1$, provided $A\ge b+2$.
We allow $b=0$.
\end{lem}

\begin{proof}
Place $s\ge1$ bars in the $n$ cyclic gaps of a word, at least one
at every descent, and distinguish one of the bars. For a word with
$d$ descents this can be done in
$s\binom{n+s-d-1}{n-1}$ ways. On the other hand, starting at the
distinguished bar we read $s$ weakly increasing strings, some
possibly empty. We need only distribute the copies of each letter
among the strings and specify which of the $n$ positions carries
the first letter read. Consequently
\begin{equation}\label{eq:bars}
 \frac{C_m(t)}{(1-t)^n}
 =\one_{\abs{\supp m}=1}
   +n\sum_{s\ge1}\frac{t^s}s\prod_i\binom{s+m_i-1}{m_i}.
\end{equation}
This proves the symmetry, which is perhaps a little surprising from
the definition by descents.

For $\sum_j b_j=N\ge1$, adding a copy of $i$ multiplies the product
on the right by $(s+b_i)/(b_i+1)$. Applying
$t\frac{\mathrm d}{\mathrm dt}+b_i$ gives
\begin{equation}\label{eq:insert}
 C_{b+e_i}(t)=\frac{N+1}{N(b_i+1)}
 \bigl((b_i+(N-b_i)t)C_b(t)+t(1-t)C_b'(t)\bigr).
\end{equation}
The constant term satisfies the same identity.

Let $D=\deg C_b$. Notice that $D\le N-b_i$. Indeed, between any
two successive occurrences of $i$ on the circle at least one edge
fails to be a descent. Assume by induction that $C_b$ has only
real nonpositive roots, the case $N=1$ being clear. Perturb these
roots to distinct negative numbers, and increase $b_i$ and $N-b_i$
slightly in the parentheses in~\eqref{eq:insert}, so that the two
constants are positive and the second exceeds $D$. At a zero of the
perturbed $C_b$ the expression in parentheses has sign opposite
to that of $C_b'(t)$. Its leading coefficient
and its value at zero are positive. We obtain one root in each gap,
one to the left of the first root and one between the last root
and zero. For $D=0$ the assertion is immediate. Taking limits
proves the first claim.

Finally take the coefficient of $t^d$ in~\eqref{eq:insert} and
divide by $\prod_j F_d((b+e_i)_j)$. Up to a positive factor
independent of $i$, what remains is
\[
 a_d(b)+\left(\frac{N+1}{d+b_i}-1\right)a_{d-1}(b).
\]
We gain at least as much by adding the less frequent letter.
Applying this to a word with the two multiplicities $A-1,b$ proves
the lemma.
\end{proof}

\subsection{The cost of unequal block sizes}\label{ssc:means}
Divide $C_m$ by $C_m(1)$. Factoring the polynomial, we see that
this is the probability generating function of a sum $X_m$ of
independent Bernoulli variables, some possibly constant. We shall
write $\mu$ and $V$ for its mean and variance.

We shall need two averages. Choose a summand in
\eqref{eq:mixture} with probability $C_m(1)/(\ell H(1))$, and then
a word of content $m$ uniformly. We denote expectation over the
first choice by $\E$, and the corresponding expectation conditional
on $X_m=d$ by $\E_d$. Thus in the second case the weight of the
summand is $a_d(m)/(\ell h_d)$.

Complete $m$ by zeros to a vector of length $k$, and put
\[
 Q=\sum_i m_i^2,\qquad
 B=\frac{Q-nr}{2(n-1)}
  =\frac{\sum_i(m_i-r)^2}{2(n-1)}.
\]
A given edge is a descent with probability
$(n^2-Q)/(2n(n-1))$. Hence
\[
 \mu=M-B.
\]
This explains our choice of $M$. It is the mean one would obtain
if all $k$ blocks had size $r$, whether or not $r$ is integral.
How much do we lose by allowing the sizes to vary?

\begin{lem}\label{lem:variance}
We have $\E B\le1/2$. Moreover, there is a number $W=W(n,k)\ge30$
such that for every summand
\[
 W-B/2\le V\le W.
\]
\end{lem}

\begin{proof}
We first compute the variance. Put
\[
 S=\sum_i\binom{m_i}2=\frac{Q-n}2,\qquad
 T=\sum_i\frac{m_i(m_i-1)(2m_i-1)}6.
\]
These are the sum and the sum of squares of the shifts in the
rising factorials in~\eqref{eq:bars}. Thus, up to a constant
factor, the polynomial in $s$ multiplying $t^s$ there is
\[
 s^{n-1}+Ss^{n-2}+\tfrac12(S^2-T)s^{n-3}+\cdots.
\]
Substitute $t=e^{-z}$. Differentiating $1/(e^z-1)$ gives
$\sum_{s\ge1}s^je^{-sz}=j!z^{-j-1}+O(1)$ as $z\downarrow0$.
We obtain
\[
 \frac{C_m(e^{-z})}{C_m(1)}
 =\left(\frac{1-e^{-z}}z\right)^n
 \left(1+\frac{S}{n-1}z+
 \frac{S^2-T}{2(n-1)(n-2)}z^2+O(z^3)\right).
\]
Twice the quadratic coefficient of the logarithm is
\begin{equation}\label{eq:V}
 V=\frac n{12}-\frac{T-S^2/(n-1)}{(n-1)(n-2)}.
\end{equation}

Again substitute $m_i=r$ formally, this time in~\eqref{eq:V}, and
call the resulting number $W$. We have
\[
 W=\frac{n(1-1/k^2)}{12}
 +\frac{n(k-1)(kn+2k-5n+2)}{12k^2(n-2)(n-1)^2}\ge30,
\]
as $\abs{kn+2k-5n+2}\le k(n+2)$ bounds the second term in absolute
value by $0.01$. By Cauchy--Schwarz, $\sum_i m_i^3\ge Q^2/n$, whence
\[
 T-\frac{S^2}{n-1}\ge\frac{2Q^2/n-3Q+n}6-\frac{(Q-n)^2}{4(n-1)}.
\]
The right hand side is increasing in $Q$, its derivative being
$Q(n-4)/(6n(n-1))+1/(2(n-1))$. As $Q\ge nr$ and equality holds
throughout for the formal choice $m_i=r$, we have $V\le W$.

In the other direction, expand about $r$. We get
\[
 W-V=\left(\frac r{n-1}+\frac1{(n-1)(n-2)}\right)B
      -\frac{B^2}{n-2}+\frac{\sum_i(m_i-r)^3}{3(n-1)(n-2)}.
\]
Bound the sum of cubes by $(2(n-1)B)^{3/2}$. Completing the square
in $\sqrt B$ bounds the last two terms together by
$2(n-1)B/(9(n-2))$. As $r\le n/4$, this gives $W-V\le B/2$.

To compute $\E B$ we can go back to the hypersimplex itself.
Write $e_j=[s^j]L(s)$. The same expansion at $t=e^{-z}$, now for
$H(t)/H(1)$, gives
\[
 M-\E B=\frac n2-\frac{e_{n-2}}{(n-1)e_{n-1}}.
\]
Let $U,Z$ be the normalized volumes of $\Delta_{k,n-1}$ and
$\Delta_{k-1,n-1}$, respectively. Then
\begin{equation}\label{eq:volumes}
 (n-1)!e_{n-1}=kU+(n-k)Z,\qquad
 (n-2)!e_{n-2}=\tfrac n2(U+Z).
\end{equation}
Indeed, by~\eqref{eq:count},
\[
 U=\sum_{j=0}^{k-1}(-1)^j\binom{n-1}j(k-j)^{n-2},
 \qquad Z=\sum_{j=0}^{k-1}(-1)^j\binom{n-1}j(k-1-j)^{n-2}.
\]
In taking the two highest coefficients in~\eqref{eq:count}, use
$(k-j)\binom nj=k\binom{n-1}j-(n-k)\binom{n-1}{j-1}$ for the
first and $(n-2j)\binom nj=n(\binom{n-1}j-\binom{n-1}{j-1})$
for the second. This proves~\eqref{eq:volumes}. As $n-k\ge k$,
the quotient of the second expression in~\eqref{eq:volumes} by the
first is at most $r/2$. Hence
\[
 \E B\le M-\frac n2+\frac r2=\frac{n-r}{2(n-1)}\le\frac12.
 \qedhere
\]
\end{proof}

\subsection{Splitting off a block}\label{ssc:conditioning}
We have lost, on average, at most half a descent. Unfortunately,
this tells us very little should we insist on having, say, precisely
two descents. We shall need the following substitute.

\begin{lem}\label{lem:conditioning}
For $d\ge1$ and $h_d>0$ we have
\begin{equation}\label{eq:EdB}
 \E_d B\le\frac n{2(n-1)}\left(c+1+\frac{r+c}d\right),\qquad
 c=\begin{cases}4& d<25,\\[2pt]3/2& d\ge25.\end{cases}
\end{equation}
\end{lem}

\begin{proof}
There are two reasons for the sizes to differ from $r$. We may
have too few blocks to begin with. And even for a prescribed
number of blocks the sizes vary.

\smallskip
\emph{How many blocks do we have?}
Denote the contribution of the partitions with $\ell$ blocks to
$h_d$ in~\eqref{eq:mixture} by $\Omega_\ell$. We claim that
\begin{equation}\label{eq:split}
 G(k-\ell)(n-k-\ell)\Omega_\ell
 \le 2\ell(\ell+1)\Omega_{\ell+1},\qquad
 G=\frac{9d(d+1)}{2(d+2)^2},
\end{equation}
where $\Omega_{k+1}=0$.

The freedom we have here is that the two parts of a new block
can be taken from \emph{different} blocks. Indeed, given $p,q$ in
\eqref{eq:mixture}, choose $i,j$, possibly equal, and
\[
 1\le u<p_i,\qquad 1\le v<q_j.
\]
There are $(k-\ell)(n-k-\ell)$ choices. Retain those with
$u+v\le(p_i+q_j)/2$, hence at least half by the involution
$(u,v)\mapsto(p_i-u,q_j-v)$. Remove $u$ from $p_i$ and $v$ from
$q_j$ and append $(u,v)$ as the last block. To reverse this we need
only specify $i,j$, giving at most $\ell^2$ possibilities.

What have we gained in the number of words with $d$ descents?
Put $F=F_d$ and add a zero to the old content. By
Lemma~\ref{lem:realrooted} it suffices to show that the product of
the $F(m_i)$ increases by a factor of at least $G$ under our
operation, provided we obtain the new content by balancing pairs.
Recall that $F(v+1)/F(v)=(d+v)/(v+1)$ decreases weakly with $v$.
In particular the product increases weakly under each such
balancing. For triples of equal sum we need only check that the
maximum does not increase and the minimum does not decrease. This
is the elementary majorization criterion, obtained by transferring
one unit at a time from an excess entry to a deficient one in the
decreasing rearrangements.

If $i=j$, a part $A\ge4$ splits into two parts at least $2$.
The gain in the product is therefore at least
\[
 \frac{F(A-2)F(2)}{F(A)}\ge\frac{F(2)^2}{F(4)}.
\]
If $i\ne j$, write $A\ge b\ge3$ for the old sizes. The triple
$(A,b,0)$ is now replaced by three parts between $2$ and $A$,
by our restriction on $u+v$. For $b\ge4$ compare with $(A,b-2,2)$
to obtain the same bound. For $b=3$ the largest new part is at
most $A-1$, since $p_i+q_j\le A+b-2$. Compare with $(A-1,2,2)$
to obtain a gain of at least
\[
 \frac{F(A-1)F(2)^2}{F(A)F(3)}\ge\frac{F(2)^3}{F(3)^2}.
\]
But
\[
 \frac{F(2)^2}{F(4)}=\frac{6d(d+1)}{(d+2)(d+3)}
 \ge\frac{F(2)^3}{F(3)^2}=G.
\]
Summing over the choices proves~\eqref{eq:split}, as the sums of
the $a_d$ before dividing by the number of possible cuts are
$\ell\Omega_\ell$ and $(\ell+1)\Omega_{\ell+1}$, respectively.

Set $R=(k-\ell)/\ell$ and $u_0=\E_d R$. Divide~\eqref{eq:split}
by $G\ell^2$ and sum over $\ell$. On the right hand side use
$(\ell+1)/\ell\le1+2/(\ell+1)$ and shift the index. By Jensen's
inequality,
\begin{align*}
 (r-1)u_0^2+(r-2)u_0
 &\le\E_d\bigl((r-1)R^2+(r-2)R\bigr)\\
 &\le\frac2G\E_d\left(1+\frac2\ell\right)
 =\frac2G\left(1+\frac{2(1+u_0)}k\right).
\end{align*}
We claim $u_0\le c/r$. The difference of the outer expressions has
a unique positive zero, so substitute $c/r$ for $u_0$. We have to
compare
\[
 c+\frac{c^2-2c}r-\frac{c^2}{r^2}
 \quad\text{and}\quad
 \frac2G\left(1+\frac{2(r+c)}n\right).
\]
For $c=4$, the first is at least $4$ and the second at most
$3+16/n$, since $G\ge1$ and $2\le r\le n/4$. For $d\ge25$ we
have $G\ge4$. Taking $c=3/2$, the first is at least $9/16$ for
$2\le r\le3$, and at least $1$ for $r\ge3$. The respective upper
bounds for the second are $1/2+4.5/n$ and $3/4+1.5/n$. Thus
\begin{equation}\label{eq:blocks}
 \E_d(n/\ell)=r(1+u_0)\le r+c.
\end{equation}

\smallskip
\emph{How large are the blocks?}
Prescribe $\ell$. A content $m$ occurs with weight proportional to
\[
 a_d(m)\,[y^k]\prod_{i=1}^{\ell}(y+\cdots+y^{m_i-1}).
\]
Even the number of decorations favours balancing. Indeed, on
replacing $A,b$ by $A-1,b+1$ the product of the two corresponding
factors increases by $y^{b+1}+\cdots+y^{A-1}$.

Fix all but two of the sizes, say $m_i,m_j$, and write
$\sigma=m_i+m_j$. Compare the distribution of $m_i=v$ with the
one given by the weights
\[
 F(v)F(\sigma-v),\qquad 0\le v\le\sigma.
\]
By Lemma~\ref{lem:realrooted} and the preceding observation, the
ratio of the actual to the comparison weights is symmetric and
decreases weakly with $\abs{2v-\sigma}$, being zero outside
$2\le v\le\sigma-2$. Thus the expectation of $(2v-\sigma)^2$ can
only be larger for the comparison weights, as oppositely ordered
functions have nonpositive covariance.

For these latter weights the mean is $\sigma/2$ and the second
factorial moment is $\sigma(\sigma-1)d(d+1)/(2d(2d+1))$, by
differentiating the first factor in
$(1-y)^{-d}(1-y)^{-d}$ twice and comparing coefficients. Hence
\[
 \E_d\bigl[(m_i-m_j)^2\mid\ell,(m_a)_{a\ne i,j}\bigr]
 \le\frac{\sigma(\sigma+2d)}{2d+1}.
\]
Sum over $i<j$. As
\[
 \sum_{i<j}(m_i-m_j)^2=\ell Q-n^2,\qquad
 \sum_{i<j}(m_i+m_j)^2=(\ell-2)Q+n^2,
\]
we obtain
\[
 \E_d[Q\mid\ell]\le\frac{(d+1)n^2+d(\ell-1)n}{d\ell+1}
 \le n\left(\frac n\ell+1+\frac n{d\ell}\right).
\]
Now average over $\ell$ and use~\eqref{eq:blocks}. Subtracting $nr$
and dividing by $2(n-1)$ gives precisely~\eqref{eq:EdB}.
\end{proof}

\subsection{Comparing two consecutive coefficients}\label{ssc:monotone}
We recall a useful form of the comparison of mean and mode for
sums of independent Bernoulli variables, cf.~\cite{Dar64}. Write
$p_j$ for the probability of obtaining $j$, and $\mu,V$ for the
mean and variance. Then
\begin{align}
 p_{d+1}&\le p_d &&(d\ge\mu),\label{eq:mode}\\
 \frac{p_d}{p_{d-1}}&\ge1+\frac{\mu-d}V
                 &&(V>0,\ p_{d-1}>0).\label{eq:tilt}
\end{align}

Let us briefly recall the argument. Discard constant summands by
translation. Denote the success probabilities by $\alpha_i$, and
the distribution obtained by leaving out trial $i$ by $q^{(i)}$.
Conditioning on that trial gives
\[
 (\mu-j)p_j=\sum_i\alpha_i(1-\alpha_i)
                 \bigl(q_j^{(i)}-q_{j-1}^{(i)}\bigr).
\]
Each $q^{(i)}$ is log-concave with interval support by Newton's
inequalities. If $p_{j+1}>p_j>0$, then $q_j^{(i)}>q_{j-1}^{(i)}$
for every $i$. Indeed, otherwise $q_{j+1}^{(i)}\le q_j^{(i)}$ as
well, contradicting the increase upon putting back trial $i$.
Hence $\mu>j$, proving~\eqref{eq:mode}. Similarly
$p_{j-1}>p_j>0$ implies $\mu<j$. In particular an integral mean is
a mode.

Now give $j$ weight proportional to $\lambda^jp_j$, choosing
$\lambda>0$ so that the mean becomes $d$. For $d$ interior to the
support this is possible by continuity. We still have a sum of
independent Bernoulli variables, with parameters
$\lambda\alpha_i/(1+(\lambda-1)\alpha_i)$. Thus
$\lambda p_d\ge p_{d-1}$, and
\[
 \mu-d=(1-\lambda)\sum_i
 \frac{\alpha_i(1-\alpha_i)}{1+(\lambda-1)\alpha_i}
 \le (\lambda^{-1}-1)V.
\]
Indeed, the denominators are at least $\lambda$ for $\lambda\le1$
and at most $\lambda$ otherwise. This proves~\eqref{eq:tilt}. If
$D$ is the upper endpoint of the support and $d=D$ or $D+1$, use
$V\le D-\mu$.

\smallskip
\emph{To the right of $M$.}
As $\mu=M-B\le M$ for every summand,~\eqref{eq:mode} immediately
gives $h_{d+1}\le h_d$ for $d\ge M$.

\smallskip
\emph{To the left of $M$.}
Here we shall have to use~\eqref{eq:tilt} quantitatively. Put
$x=M-d\ge0$. We claim that for each summand of~\eqref{eq:mixture}
\begin{equation}\label{eq:pointwise}
 p_d\ge p_{d-1}\left(1+\frac{x-3B/2}W\right).
\end{equation}
We may assume the right hand side is positive. This excludes
$V=0$, for then $\mu=d-1$, so $x=B-1$ and $W\le B/2$ by
Lemma~\ref{lem:variance}. If $x\ge B$, use~\eqref{eq:tilt} and
$V\le W$. If $x<B$, then $W>B/2$ by our assumption, and
\[
 \frac{x-B}V\ge\frac{x-B}{W-B/2}\ge\frac{x-3B/2}W,
\]
the last inequality amounting to $B(W+x-3B/2)\ge0$.

Suppose now that $h_d<h_{d-1}$. We can exclude $d=1,2$ directly.
Indeed $h_1=\binom nk-n>1$, and counting just the vectors with $k-1$
twos and two ones gives
\[
 L(2)\ge\binom n{k-1}\binom{n-k+1}2
 =\binom nk\frac{k(n-k)}2\ge(n+1)L(1),
\]
whence $h_2\ge h_1$. Put $j=d-1\ge2$. Averaging~\eqref{eq:pointwise}
gives
\[
 h_d\ge h_j\left(1+\frac{x-\tfrac32\E_j B}W\right).
\]
Notice how the factor $p_{d-1}$ has forced us to condition on
the winding number. By Lemma~\ref{lem:conditioning}, with $c$
chosen for $j$, we obtain
\begin{equation}\label{eq:left}
 x<\tfrac32\E_j B\le\frac{3n}{4(n-1)}
                  \left(c+1+\frac{r+c}j\right).
\end{equation}
If $j<n/4$, the right hand side is bounded above by
$\frac{3n}{4(n-1)}(7+n/8)<n/8-1$, whereas
$x\ge3n/8-j-1>n/8-1$. Thus $j\ge n/4$, and we may use $c=3/2$
to conclude
\[
 x<\frac{3n}{4(n-1)}\left(3.5+\frac6n\right)<2.7.
\]
This proves the first inequality of Theorem~\ref{thm:ranges}.

\subsection{At the maximum}\label{ssc:concavity}
We are left with an interval of length $2.7$. It is tempting to
appeal to the central limit theorem here. We need, however, an
estimate on the \emph{second difference}
\[
 K_d(p)=2p_d-p_{d-1}-p_{d+1}.
\]
We give the constants as they determine how many hypersimplices
we shall have to check individually.

\begin{lem}\label{lem:local}
Let $p$ be the distribution of a sum of independent Bernoulli
variables of mean $\mu$ and variance $V\ge15$. Put
$f(y)=(1-y^2)e^{-y^2/2}$. Then
\[
 \left|\sqrt{2\pi}\,V^{3/2}K_d(p)-
 f\left(\frac{d-\mu}{\sqrt V}\right)\right|\le\frac2{\sqrt V}.
\]
\end{lem}

\begin{proof}
Write $\phi$ for the centered characteristic function and
$a(t)=2-2\cos t$. By Fourier inversion,
\[
 2\pi K_d(p)=\int_{-\pi}^{\pi}e^{-\mathrm i t(d-\mu)}a(t)\phi(t)\,\mathrm dt.
\]
Replace $a(t)\phi(t)$ by $t^2e^{-Vt^2/2}$ and integrate over the
real line. Differentiating the Gaussian integral twice gives
$\sqrt{2\pi}\,V^{-3/2}f((d-\mu)/\sqrt V)$. Thus we have to bound
the error in the integral, multiplied by $V^2/\sqrt{2\pi}$, by $2$.

For a centered Bernoulli factor $\phi_i$ of variance $v_i$,
\[
 \abs{\phi_i(t)}^2=1-2v_i(1-\cos t),\qquad
 \abs{\phi_i(t)-e^{-v_it^2/2}}\le
 \frac{v_i\abs t^3}6+\frac{v_i^2t^4}8,
\]
by Taylor expansion, as the third absolute moment is at most $v_i$.
On $\abs t\le1$, we have $1-\cos t\ge0.459t^2$, so both factors
being compared have modulus at most $e^{-0.459v_it^2}$. Replace
one factor at a time. Since $v_i\le1/4$ and the remaining variance
is at least $V-1/4$, we get
\[
 \abs{\phi(t)-e^{-Vt^2/2}}
 \le(1/6+1/32)V\abs t^3e^{-0.45Vt^2}.
\]
Using $a(t)\le t^2$, we bound the resulting error, with the
indicated normalization, by
\[
 \frac{(1/6+1/32)V^3}{\sqrt{2\pi}}
 \int_\R\abs t^5e^{-0.45Vt^2}\,\mathrm dt
 =\frac{2(1/6+1/32)}{0.45^3\sqrt{2\pi}}<1.74.
\]
Replacing $a(t)$ by $t^2$ in the Gaussian integral costs at most
$1/(4\sqrt V)<0.065$, as $\abs{a(t)-t^2}\le t^4/12$.

Finally, on $[1,\pi]$ we have
$1-\cos t\ge0.45+0.7(t-1)$. Use the derivative up to $\pi/2$
and concavity thereafter, checking the endpoints. Hence the two
tails of the original integral together contribute at most
\[
 \frac{8V}{0.7\sqrt{2\pi}}e^{-0.45V}<0.081,
\]
using $a(t)\le4$. Those of the Gaussian integral contribute at most
$2(V+1)e^{-V/2}/\sqrt{2\pi}<0.008$ by integration by parts.
Both bounds decrease for $V\ge15$. The four contributions add up
to less than $2$.
\end{proof}

\begin{proof}[Conclusion of the proof of Theorem~\ref{thm:ranges}]
Let $0\le x=M-d\le2.7$. We would like to average
Lemma~\ref{lem:local}. There are two minor inconveniences. The
variance depends on the summand, and may even vanish. We therefore
normalize with $W$ and estimate the loss in terms of $B$.

More precisely, put $J=\sqrt{2\pi}\,W^{3/2}K_d(p)$ for each
summand. We claim
\begin{equation}\label{eq:J}
 J\ge1-\frac{3(2.7)^2}{2W}-\frac{2.2B}{\sqrt W}-\frac BW
       -\frac2{\sqrt W}\left(1+\frac{3B}W\right).
\end{equation}

Suppose first $V\ge W/2$. Apply the chord bound for $(1-u)^{-a}$
on $[0,1/2]$ to $u=1-V/W\le B/(2W)$. Thus for $a=1,3/2,2$,
\[
 (W/V)^a\le1+(2^a-1)B/W.
\]
Put $y=(B-x)/\sqrt V$. By differentiation,
$f(y)\ge-1/2$ and $f(y)\ge1-3y^2/2$, hence also
$f(y)\ge1-3\abs y/2$. If $B\le2x$, then $\abs{B-x}\le x$ and
\[
 f(y)\ge1-\frac{3(2.7)^2}{2W}(1+B/W).
\]
For $B>2x$, we have $f(y)\ge1-3\sqrt2 B/(2\sqrt W)$. In either
case, as $W\ge30$,
\[
 f(y)\ge1-\frac{3(2.7)^2}{2W}-\frac{2.2B}{\sqrt W}.
\]
Multiplication by $(W/V)^{3/2}$ costs at most $B/W$ since
$f\ge-1/2$. The error in Lemma~\ref{lem:local} contributes at most
$2(W/V)^2/\sqrt W$, proving~\eqref{eq:J} in this case.

Suppose then that $V<W/2$. By Lemma~\ref{lem:variance}, $B>W$.
This puts us so far to the right of the mean that even an estimate
for the entire tail suffices. Indeed, $d-1-\mu=B-x-1>W-3.7$.
For a centered Bernoulli variable $Y$ of variance $v$, expanding
the exponential gives $\E e^Y\le1+(e-2)v$ since $\abs Y\le1$.
Independence and Markov's inequality give
\[
 p_{d-1}+p_{d+1}\le\Prob(X_m\ge d-1)
 \le\exp\bigl(-W+3.7+(e-2)W/2\bigr)\le e^{-W/2}.
\]
Hence $J\ge-\sqrt{2\pi}\,W^{3/2}e^{-W/2}>-1$, while the right
hand side of~\eqref{eq:J} is smaller than $-1$.

We may now average~\eqref{eq:J}, this time without conditioning.
Using $\E B\le1/2$ and $W\ge30$ gives
\[
 \begin{aligned}
 \frac{\sqrt{2\pi}\,W^{3/2}}{H(1)}(2h_d-h_{d-1}-h_{d+1})
 &=\E J\\
 &\ge1-\frac{3(2.7)^2}{60}-\frac{1.1}{\sqrt{30}}-\frac1{60}
     -\frac2{\sqrt{30}}\left(1+\frac{1.5}{30}\right)\\
 &>0.03.
 \end{aligned}
\]
This proves the remaining assertion.
\end{proof}

\section{The finite computation}\label{sec:finite}

\begin{proof}[Proof of Theorem~\ref{mthm:unimodal}]
By reflection assume $k\le n/2$. Section~\ref{sec:lowrank} takes
care of $k\le3$, and Theorem~\ref{thm:ranges} of the remaining
ranks for $n>400$.

We checked all $40\,000$ pairs
$2\le n\le400$, $1\le k\le\lfloor n/2\rfloor$, including the
small ranks. Using~\eqref{eq:count}, compute
\[
 h_d=\sum_{s=0}^d(-1)^{d-s}\binom n{d-s}L(s)
       \qquad(0\le d\le n).
\]
Read the entries in order. Once a strict
decrease has occurred, check that there is no subsequent strict
increase.

To keep the integers smaller, the accompanying program
\texttt{verify.cpp} computes the second half backwards. By
\eqref{eq:interior} and~\eqref{eq:reciprocity}, replacing $L(s)$
by $I(s)$ in the same sum gives $h_{n-d}$. We run both sums up to
$d=\lceil n/2\rceil$ and check that they agree where they overlap.
We also check positivity through the degree in~\eqref{eq:degree}
and vanishing thereafter.

All computations are over the integers. With GNU C++ and GMP one
can repeat them from the directory containing the program by running
\begin{verbatim}
g++ -O3 -std=c++17 -fopenmp verify.cpp -lgmpxx -lgmp -o verify
./verify 2 400
\end{verbatim}
The option \texttt{-fopenmp} may be omitted. All $40\,000$ pairs
passed the tests.
\end{proof}

Our proof of Theorem~\ref{mthm:unimodal} is admittedly rather
piecemeal. Even after treating the small ranks separately and
changing arguments near the maximum, we still had to resort to
a computer.

\begin{question}
Is there a more conceptual proof of Theorem~\ref{mthm:unimodal},
uniform in $k$ and $n$, which dispenses with the computer
verification? Can one, for instance, read off unimodality
from the triangulation into alcoves?
\end{question}

\section{Real-rootedness in fixed rank}\label{sec:eventual}

Let us return to the argument of Section~\ref{sec:lowrank}. What
goes wrong if we try to use it in rank four, or higher? In rank
three we discarded one of the three cube roots, at a cost of at
most one half in~\eqref{eq:norm3}. If we keep only two of the $k$th
roots, the analogous bound is $(k-2)/2$. The difficulty is quite
localized. Away from the two ends of the negative real axis, the
other $k-2$ terms are exponentially small. Close to the ends, we
shall use all $k$ of them.

Fix $k\ge3$ and let $n\ge2k$ tend to infinity. Constants in this
section may depend on $k$.
\subsection{The contribution of the smaller ranks}
Let $D=\lfloor n(k-1)/k\rfloor$ and let $A_n$ denote the first
summand of~\eqref{eq:hstar}. Thus
\[
 A_n(t)=\sum_{d\ge0}\bigl([z^{kd}]S_k(z)^n\bigr)t^d,\qquad
 H_{k,n}(t)=A_n(t)+\sum_{i=1}^{k-1}(-1)^i\binom ni Q_{i,n}(t),
\]
where, writing $l=k-i$,
\[
 Q_{i,n}(t)=\sum_{d\ge0}\bigl([z^{ld-i}]S_l(z)^n\bigr)t^d.
\]
Evaluate at $-x$, $x>0$. Averaging $z^i S_l(z)^n$ over the $l$th
roots of $-x$ gives
\[
 Q_{i,n}(-x)=\frac{(1+x)^n}l\sum_{z^l=-x}\frac{z^i}{(1-z)^n}.
\]
This applies to $A_n$ as well, taking $i=0$. As in rank three,
single out the two $k$th roots nearest to $1$, and put
\[
 d_l(x)=\abs{1-x^{1/l}e^{\mathrm i\pi/l}},\qquad
 F_n(x)=\frac2k\frac{(1+x)^n}{d_k(x)^n}.
\]
We have
\begin{equation}\label{eq:pert}
 \frac{\abs{H_{k,n}(-x)-A_n(-x)}}{F_n(x)}
 \le\frac k2\sum_{i=1}^{k-1}\binom ni x^{i/(k-i)}
       \left(\frac{d_k(x)}{d_{k-i}(x)}\right)^n.
\end{equation}

Why should the terms of smaller rank be small? Taking a fractional
power moves the root nearest to $1$ closer still. More precisely,
for $0<x\le1$ and $l<k$ we have
\begin{equation}\label{eq:contract}
 \frac{d_k(x)}{d_l(x)}\le1-\frac{x^{1/k}}{6k}.
\end{equation}
Indeed, for $l\ge2$ write $w=x^{1/l}e^{\mathrm i\pi/l}$ and $p=l/k$.
Integrating along the segment from $w$ to $1$ gives, for the
principal power,
\[
 \frac{1-w^p}{1-w}=p\int_0^1\bigl(u+(1-u)w\bigr)^{p-1}\,\mathrm du.
\]
As $\operatorname{Re}w\ge0$, the modulus of $u+(1-u)w$ is at
least $u$, and even at least $3u$ for $0\le u\le\abs w/4$.
Thus the modulus of the quotient is bounded by
\[
 1-(1-3^{p-1})(\abs w/4)^p\le1-\frac{x^{1/k}}{6k},
\]
using $1-3^{p-1}\ge2(1-p)/3$. This proves~\eqref{eq:contract},
also for $l=1$ since $d_1(x)\ge d_2(x)$.

Put $u=\min(x,1/x)^{1/k}$. As $d_l(x)=x^{1/l}d_l(1/x)$, for
$n\ge2k$ and $l=k-i$ we obtain
\begin{equation}\label{eq:both}
 \binom ni x^{i/l}\left(\frac{d_k(x)}{d_l(x)}\right)^n
 \le n^i u^{ki/l} e^{-nu/(6k)}.
\end{equation}
Indeed, for $x\ge1$ the power of $u$ on the right before estimating
is $(n-k)i/l\ge ki/l$.
Maximizing in $u$ gives $O_k(n^{i-ki/l})=O_k(n^{-i^2/l})$.
In particular
\begin{equation}\label{eq:eps}
 \varepsilon_n=\sup_{x>0}
 \frac{\abs{H_{k,n}(-x)-A_n(-x)}}{F_n(x)}
 =O_k(n^{-1/(k-1)})\longrightarrow0.
\end{equation}

\subsection{What happens at the ends?}
To make use of~\eqref{eq:eps}, we have to find points between
successive roots of $A_n$ at which $A_n(-x)/F_n(x)$ stays away
from zero. Let us first understand the roots closest to zero.
Consider all the sections
\[
 P_{n,a}(t)=\sum_{j\ge0}\bigl([z^{kj+a}]S_k(z)^n\bigr)t^j,
 \qquad 0\le a<k.
\]
By a theorem of Jochemko~\cite[Proposition~3.4]{Joc18},
\[
 P_{n,k-1}\prec\cdots\prec P_{n,0}=A_n
\]
are strictly mutually interlacing. In particular every pair has
alternating negative roots, with no coincidences, and $A_n$ has
$D$ distinct negative roots.

Now $S_k(z/n)^n$ converges to $e^z$ locally uniformly. Taking
sections gives
\begin{equation}\label{eq:limPa}
 n^{-a}P_{n,a}(t/n^k)\longrightarrow
 E_a(t)=\sum_{j\ge0}\frac{t^j}{(kj+a)!}
\end{equation}
locally uniformly in the complex plane. Indeed, Cauchy's estimate
on a circle of radius $R$ bounds the coefficient of $z^m$ uniformly
in $n$ by $C_RR^{-m}$, and we may take $R^k>\abs t$.

The roots of the $E_a$ are negative by Rouch\'e's theorem and
$E_a(0)=1/a!$. Why should they still be simple? Suppose two roots
of one of the sections coalesce in the limit. By interlacing, a
root of \emph{every} other section is caught between them. Thus a
multiple root $\xi$ of $E_a$, which by Rouch\'e's theorem arises in
just this way, would be a common root of all the $E_b$. But
\[
 \sum_{b=0}^{k-1}z^bE_b(z^k)=e^z,
\]
and we need only take $z^k=\xi$ to obtain a contradiction.

What about the roots tending to infinity? Put $a=a_n=n(k-1)-kD$.
By symmetry of the coefficients of $S_k(z)^n$,
\[
 t^DA_n(1/t)=P_{n,a}(t).
\]
Thus, along a fixed residue class $a_n=a$, we have
\begin{equation}\label{eq:limA}
 A_n(t/n^k)\longrightarrow E_0(t),\qquad
 n^{-a}(t/n^k)^DA_n(n^k/t)\longrightarrow E_a(t).
\end{equation}
Both convergences are locally uniform in the complex plane, the
second expression being read as a polynomial at zero.

For $t<0$ we may replace $A_n$ in~\eqref{eq:limA} by $H_{k,n}$.
Indeed, writing $c=\cos(\pi/k)$, we have for $u>0$
\begin{equation}\label{eq:limF}
 \begin{aligned}
 F_n(u/n^k)&\longrightarrow\frac2k e^{cu^{1/k}},\\
 n^{-a}(u/n^k)^D F_n(n^k/u)&\longrightarrow
                \frac2k u^{-a/k}e^{cu^{1/k}}.
 \end{aligned}
\end{equation}
The first follows by expanding $d_k(u/n^k)$, the second by
reciprocity. These limits are locally uniform for $u>0$, so our
assertion follows from~\eqref{eq:eps}.

\subsection{How many roots have we left out?}\label{ssc:counting}
Write
\[
 \alpha=\pi/k,\qquad \beta=\pi-\alpha,\qquad
 x=r^k,\qquad \theta=-\arg(1-re^{\mathrm i\alpha}).
\]
As $r$ runs from zero to infinity, $\theta$ runs from zero to
$\beta$, and
\begin{equation}\label{eq:thetak}
 \theta'(r)=\frac{\sin\alpha}{1-2r\cos\alpha+r^2},
 \qquad r=\frac{\sin\theta}{\sin(\theta+\alpha)}.
\end{equation}
As before, put $\varphi=n\theta$. We obtain
\begin{equation}\label{eq:normk}
 \frac{A_n(-r^k)}{F_n(r^k)}=\cos\varphi+R_n(r),\qquad
 R_n(r)=\frac12\sum_b
  \left(\frac{\sqrt{1-2r\cos\alpha+r^2}}{1-re^{\mathrm i b}}\right)^n,
\end{equation}
where $b$ runs through the arguments of the $k$th roots of $-1$
other than $\pm\alpha$.

We wish to count \emph{exactly} the roots of $A_n$ accounted for
by the cosine. This is why we estimate the derivative as well.
Set $\eta=r/(1+r)^2$. As
\[
 \frac{1-2r\cos\alpha+r^2}{1-2r\cos b+r^2}
 \le1-2(\cos\alpha-\cos b)\eta,
\]
and the logarithmic derivative of each summand with respect to
$\varphi$ is the bounded function
\[
 \frac{(r-\cos\alpha)+(1-r\cos\alpha)e^{\mathrm i b}}
      {\sin\alpha(1-re^{\mathrm i b})},
\]
we have, for some $C_k,\gamma_k>0$,
\[
 \abs{R_n}+\left|\frac{\mathrm dR_n}{\mathrm d\varphi}\right|
 \le C_ke^{-\gamma_kn\eta}.
\]
By~\eqref{eq:thetak}, $\eta$ is comparable, up to factors depending
only on $k$, to $\min(\theta,\beta-\theta)$. Choose an integer
$J=J(k)$ large enough that both errors are less than $1/4$ for
\begin{equation}\label{eq:bulk}
 J\pi\le\varphi\le(D-J)\pi,
\end{equation}
and then take $n$ large enough that $D>2J$.

Between $j\pi$ and $(j+1)\pi$ in~\eqref{eq:bulk} we now have
precisely one root of $A_n(-r^k)$. Indeed, the signs at the two ends are
opposite, and any root has to lie where $\abs{\cos\varphi}<1/4$.
There $\sin\varphi$ has constant sign and absolute value greater
than $\sqrt{15}/4$, making~\eqref{eq:normk} strictly monotone.
At the multiples of $\pi$ the left hand side has absolute value
greater than $3/4$. Thus~\eqref{eq:eps} gives the same alternating
signs for $H_{k,n}$ for large $n$. We have found at least $D-2J$
distinct negative roots of $H_{k,n}$.

\begin{proof}[Conclusion of the proof of Theorem~\ref{mthm:eventual}]
There are precisely $2J$ roots of $A_n$ left to account for. Let
$r_-$ and $r_+$ correspond to the two endpoints of~\eqref{eq:bulk}.
The remaining roots lie in
\[
 (-r_-^k,0)\qquad\text{and}\qquad(-\infty,-r_+^k).
\]
Fix $a_n=a$ as before. By~\eqref{eq:thetak},
\[
 nr_-\longrightarrow\frac{J\pi}{\sin\alpha},\qquad
 n/r_+\longrightarrow\frac{(J+a/k)\pi}{\sin\alpha}.
\]
Thus in the coordinates of~\eqref{eq:limA} the intervals tend to
$(-U,0)$ and $(-V_a,0)$, respectively, where
\[
 U=\left(\frac{J\pi}{\sin\alpha}\right)^k,\qquad
 V_a=\left(\frac{(J+a/k)\pi}{\sin\alpha}\right)^k.
\]
Neither $E_0(-U)$ nor $E_a(-V_a)$ vanishes. Indeed, at the two
endpoints of~\eqref{eq:bulk} the normalized absolute values are
greater than $3/4$, and both limits in~\eqref{eq:limF} are positive.
Neither function vanishes at zero either.

Consequently $E_0$ on $(-U,0)$ and $E_a$ on $(-V_a,0)$ have,
between them, precisely $2J$ roots. To see this, surround the roots
of each function in its interval by small disjoint discs and apply
Rouch\'e's theorem to~\eqref{eq:limA}. On the remaining closed
parts of the intervals, enlarged slightly at either end to allow
for the moving endpoints, the limiting functions are bounded away
from zero.

Finally each of these roots is simple. Choose disjoint intervals
about them in each of the two coordinates, with opposite signs at
their endpoints. It is here that convergence for negative real $t$
alone suffices. By~\eqref{eq:eps} and~\eqref{eq:limF} these signs
persist for the two rescalings of $H_{k,n}$, giving the missing
$2J$ roots outside~\eqref{eq:bulk}. Together we have $D$ distinct
negative roots. This exhausts the degree by~\eqref{eq:degree}.
There are only $k$ residue classes to consider.
\end{proof}

\end{document}